\documentclass[12pt]{amsart}
\usepackage[margin=1in]{geometry}
\usepackage{amsmath,amssymb,amsthm}
\usepackage{tikz-cd}
\usepackage[hidelinks]{hyperref}

\newtheorem{theorem}{Theorem}[section]
\newtheorem{proposition}[theorem]{Proposition}
\newtheorem{lemma}[theorem]{Lemma}
\newtheorem{corollary}[theorem]{Corollary}
\theoremstyle{remark}
\newtheorem{remark}[theorem]{Remark}

\newcommand{\RP}{\mathbb{RP}}
\newcommand{\R}{\mathbb{R}}
\newcommand{\Z}{\mathbb{Z}}
\newcommand{\D}{\mathbb{D}}
\newcommand{\B}{\mathbb{B}}
\newcommand{\Ke}{\widetilde{K}}
\newcommand{\Tor}{\operatorname{Tor}}
\newcommand{\Hom}{\operatorname{Hom}}
\newcommand{\coker}{\operatorname{coker}}
\newcommand{\Sq}{\mathrm{Sq}}

\title{Complex \texorpdfstring{$K$}{K}-theory of real Milnor hypersurfaces}
\author{B. Subhash}
\address{Indian Institute of Science Education and Research Tirupati, Tirupati 517507, Andhra Pradesh, India}
\email{subhash@iisertirupati.ac.in}

\author{Ajay Singh Thakur}
\address{Department of Mathematics, Indian Institute of Technology Kanpur, Kanpur 208016, India}
\email{asthakur@iitk.ac.in}
\date{}

\usepackage{enumitem}
\begin{document}
\begin{abstract}
We compute the complex $K$-groups of the real Milnor hypersurfaces $H_{r,s}\subset\RP^r\times\RP^s$, $r\geq s$. This family includes the real flag manifolds $H_{s,s}=O(s+1)/(O(1)\times O(1)\times O(s-1))$. We give explicit generators of $\Ke^0(H_{r,s})$, and we determine the ring $K^0(H_{r,s})$. We also compute the mod-2 $K$-groups of $H_{r,s}$.
\end{abstract}
\maketitle

\section{Introduction}

The unoriented bordism ring $\mathfrak{N}_*$ of closed smooth manifolds is a polynomial algebra over $\Z_2$, with one generator in each degree not of the form $2^j-1$ \cite{Thom}. Dold \cite{Dold} showed that the Dold manifolds generate $\mathfrak{N}_*$, and their complex $K$-theory was determined by Fujii \cite{FujiiKU, FujiiRing}. Milnor \cite{Milnor} showed that the real Milnor hypersurfaces $H_{r,s}$, defined below, form another family of generators of $\mathfrak{N}_*$. In this article, we determine the complex $K$-theory of the real Milnor hypersurfaces.

For integers $r\geq1$ and $r\geq s\geq0$, the real Milnor hypersurface $H_{r,s}$ is the codimension-one submanifold of $\RP^r\times\RP^s$ defined by
\[
\sum_{i=0}^{s}x_iy_i=0,
\]
where $[x_0:\cdots:x_r]$ and $[y_0:\cdots:y_s]$ are homogeneous coordinates on $\RP^r$ and $\RP^s$, respectively. Under the projection onto the second factor, $H_{r,s}$ is the projective bundle
\[
H_{r,s}=\mathbb{P}(\xi_s^\perp\oplus\varepsilon^{r-s})
\]
over $\RP^s$. Here $\xi_s^\perp$ is the orthogonal complement of the canonical line bundle $\xi_s$ in $\RP^s\times\R^{s+1}$, and the bundle $\varepsilon^{r-s}$ is the trivial bundle of rank $r-s$.

For $s=0$, the manifold $H_{r,0}$ is the real projective space $\RP^{r-1}$, and its complex $K$-theory was computed by Adams \cite{Adams}. For $r=s$, a point of $H_{s,s}$ is a pair of orthogonal lines in $\R^{s+1}$. Thus, $H_{s,s}$ is the real flag manifold $\mathcal F(1,1,s-1)=O(s+1)/(O(1)\times O(1)\times O(s-1))$. Its double cover, the projective Stiefel manifold $V_{s+1,2}/\{\pm1\}$, has complex $K$-theory computed by Barufatti and Hacon \cite{BH}. The complex $K$-theory of related homogeneous spaces, such as oriented flag manifolds \cite{Ram} and real and oriented Grassmann manifolds \cite{PS, SZ}, has also been studied. However, to the best of our knowledge, the complex $K$-theory of real flag manifolds, and in particular of $H_{s,s}$, has not been computed. For the complex Milnor hypersurfaces, the $KO$-groups were computed in \cite{SST}.

Let $V$ be a real vector bundle over a compact space $X$. Karoubi \cite[Theorem~IV.6.45]{Karoubi} gives an exact sequence for the $K$-groups of the projective bundle $\mathbb{P}(V)$. This sequence involves the $K$-theory of Clifford module bundles over $X$. For a specific bundle, however, the Clifford module terms and the maps in this sequence have to be computed. Even then, the groups are determined only up to an extension. For the Milnor hypersurface $H_{r,s}$, which is a projective bundle over $\RP^s$, we use a direct inductive method to determine the $KU$-groups completely. We also give explicit generators of $\Ke^0(H_{r,s})$, determine the ring structure of $K^0(H_{r,s})$, and compute the mod-2 $K$-groups of $H_{r,s}$. This gives, as a special case, the complex $K$-theory of the flag manifolds $H_{s,s}$.

For $n\geq0$, we denote by $\xi_n$ the canonical line bundle over $\RP^n$. We use the same letters for the pull-backs of $\xi_r$ and $\xi_s$ to $\RP^r\times\RP^s$. Let $i\colon H_{r,s}\to\RP^r\times\RP^s$ be the inclusion and $p\colon H_{r,s}\to\RP^s$ the projection. We put
\[
\alpha=i^*(\xi_r-1),\qquad\beta=i^*(\xi_s-1)=p^*(\xi_s-1)\qquad\text{in }\Ke^0(H_{r,s}).
\]
Let $k=\lfloor r/2\rfloor$ and $u=\lfloor s/2\rfloor$. Our main results are the following.

\begin{theorem}\label{thm:odd}
Let $r=2k+1$ be odd and $0\leq s\leq r$. Then $\Ke^0(H_{r,s})\cong\Z_{2^u}\oplus\Z_{2^u}\oplus\Z_{2^k}$, generated by $\beta$, $\beta\alpha$ and $\alpha$, and
\[
\Ke^{-1}(H_{r,s})\cong\begin{cases}\Z_{2^u},&s=2u,\\\Z\oplus\Z_{2^u}\oplus\Z_{2^k},&s=2u+1.\end{cases}
\]
\end{theorem}

\begin{theorem}\label{thm:even}
Let $r=2k$ be even, and let $s\geq1$ with $(r,s)\neq(2,2)$. Then $\Ke^0(H_{r,s})\cong\Z_{2^u}\oplus\Z_{2^u}\oplus\Z_{2^k}$, generated by $\beta$, $\beta\alpha$ and $\alpha$, and
\[
\Ke^{-1}(H_{r,s})\cong\begin{cases}\Z,&s=2u,\\\Z\oplus\Z_{2^{k-1}},&s=2u+1.\end{cases}
\]
\end{theorem}

Here, $\Z_1$ denotes the trivial group.

The ring structure of $K^0(H_{r,s})$ is as follows.

\begin{corollary}\label{cor:ring}
Let $r$ be odd, or let $r$ be even and $s\geq1$ with $(r,s)\neq(2,2)$. Then
\[
K^0(H_{r,s})\cong\Z[\alpha,\beta]\big/\big(\alpha^2+2\alpha,\ \beta^2+2\beta,\ 2^k\alpha,\ 2^u\beta\big).
\]
\end{corollary}

Theorems~\ref{thm:odd} and~\ref{thm:even} and Corollary~\ref{cor:ring} cover all cases except $r$ even with $s=0$, and $(r,s)=(2,2)$. For $r$ even and $s=0$, we have $H_{r,0}=\RP^{2k-1}$, whose $KU$-groups are $\Ke^0(H_{r,0})\cong\Z_{2^{k-1}}$, generated by $\alpha$, and $\Ke^{-1}(H_{r,0})\cong\Z$. Its ring structure is $K^0(H_{r,0})\cong\Z[\alpha]/(\alpha^2+2\alpha,\ 2^{k-1}\alpha)$ \cite{Adams}. The case $(r,s)=(2,2)$ is treated separately in Proposition~\ref{prop:22}.

Taking $r=s$ in Theorems~\ref{thm:odd} and~\ref{thm:even} and Corollary~\ref{cor:ring}, we obtain the following result for the flag manifolds $H_{s,s}=\mathcal F(1,1,s-1)$.

\begin{corollary}\label{cor:flag}
Let $s\geq3$ and $u=\lfloor s/2\rfloor$. Then $\Ke^0(\mathcal F(1,1,s-1))\cong\Z_{2^u}\oplus\Z_{2^u}\oplus\Z_{2^u}$, generated by $\beta$, $\beta\alpha$ and $\alpha$, and
\[
\Ke^{-1}(\mathcal F(1,1,s-1))\cong\begin{cases}\Z,&s=2u,\\\Z\oplus\Z_{2^u}\oplus\Z_{2^u},&s=2u+1.\end{cases}
\]
Moreover,
\[
K^0(\mathcal F(1,1,s-1))\cong\Z[\alpha,\beta]\big/\big(\alpha^2+2\alpha,\ \beta^2+2\beta,\ 2^u\alpha,\ 2^u\beta\big).
\]
\end{corollary}

For $s=2$, see Proposition~\ref{prop:22}.

The main results are proved by induction on $s$, using the cofibre sequence
\[
H_{r,s-1}\hookrightarrow H_{r,s}\to S^s\vee\Sigma^s\RP^{r-1}
\]
of Theorem~\ref{thm:quot}. In Section~\ref{sec:cof}, we prove the results needed for the induction steps. They are obtained by comparing this cofibre sequence with the corresponding sequence for $\RP^r\times\RP^s$. In particular, we show that the elements $\beta^u$ and $\beta^u\alpha$ are non-zero. In Section~\ref{sec:mod2}, we compute the mod-2 $K$-groups. Section~\ref{sec:proofs} contains the proofs of our results.

\section{Cofibre sequences}\label{sec:cof}

In this section, we prove the results needed for the induction steps in the proofs of the main theorems. In Lemma~\ref{lem:nonzero}, we show that $\beta^u$ and $\beta^u\alpha$ are non-zero. In Lemma~\ref{lem:split}, we show that, for $r$ odd, the restriction map $\kappa_0^*\colon\Ke^{-1}(H_{r,2u+1})\to\Ke^{-1}(H_{r,2u})$ has a section. Both results are obtained by comparing the cofibre sequences of $H_{r,s}$ and $M_{r,s}=\RP^r\times\RP^s$.

Recall \cite{Adams} that $K^0(\RP^n)=\Z\oplus\Z_{2^{\lfloor n/2\rfloor}}$, generated by $1$ and $\xi_n-1$, with $(\xi_n-1)^2=-2(\xi_n-1)$. Furthermore, $\Ke^{-1}(\RP^n)$ is $0$ for $n$ even and $\Z$ for $n$ odd. Consider the cofibre sequence $\RP^{s-1}\hookrightarrow\RP^s\to S^s$. For $s$ even, the connecting homomorphism $\delta\colon\Ke^{-1}(\RP^{s-1})\to\Ke^0(S^s)$ is multiplication by two. The cokernel of $\delta$ is the kernel of $\Ke^0(\RP^s)\to\Ke^0(\RP^{s-1})$, which has order two. Here and throughout, multiplication by two is understood up to sign.

Recall that $p\colon H_{r,s}\to\RP^s$ is the projective bundle $\mathbb P(\xi_s^\perp\oplus\varepsilon^{r-s})$, with fibre $\RP^{r-1}$.

\begin{lemma}\label{lem:section}
Let $s$ be odd. Then the projection $p\colon H_{r,s}\to\RP^s$ has a section. In particular, $p^*\Ke^{-1}(\RP^s)\cong\Z$ is a direct summand of $\Ke^{-1}(H_{r,s})$.
\end{lemma}

\begin{proof}
Since $s+1$ is even, the map $J(y_0,y_1,\dots,y_{s-1},y_s)=(-y_1,y_0,\dots,-y_s,y_{s-1})$ satisfies $\langle Jy,y\rangle=0$. Since $J$ is orthogonal, $Jy\neq0$ for $y\neq0$. Regard $Jy$ as a vector in $\R^{s+1}\subset\R^{r+1}$. Then $([Jy],[y])$ lies in $H_{r,s}$, and $[y]\mapsto([Jy],[y])$ is a section of $p$.
\end{proof}

The restriction of the bundle $p$ to $\RP^{s-1}\subset\RP^s$ is $H_{r,s-1}$. Let $\kappa_0\colon H_{r,s-1}\to H_{r,s}$ be the inclusion.

\begin{theorem}\label{thm:quot}
For $s>0$, the quotient $H_{r,s}/H_{r,s-1}$ is homotopy equivalent to $S^s\vee\Sigma^s\RP^{r-1}$.
\end{theorem}

\begin{proof}
Let $\D^s$ and $\B^s$ denote the closed and open disks of dimension $s$, respectively. We regard $\RP^s$ as the quotient space of $\D^s$ under the identification $z\sim-z$ for $z\in\partial\D^s$. Let $\pi\colon\D^s\to\RP^s$ be the quotient map. Since $\D^s$ is contractible, the pull-back bundle $\pi^*(H_{r,s})$ over $\D^s$ is the trivial bundle $\D^s\times\RP^{r-1}$. We thus have the following commutative diagram.
\[
\begin{tikzcd}
\D^s\times\RP^{r-1}\arrow[r,"\bar\pi"]\arrow[d]&H_{r,s}\arrow[d,"p"]\\
\D^s\arrow[r,"\pi"]&\RP^s
\end{tikzcd}
\]
The bundle map $\bar\pi\colon\D^s\times\RP^{r-1}\to H_{r,s}$ is a quotient map that maps $\B^s\times\RP^{r-1}$ homeomorphically onto $H_{r,s}\setminus H_{r,s-1}$ and maps $\partial\D^s\times\RP^{r-1}$ onto $H_{r,s-1}$. Therefore, the induced map
\[
\bar\pi\colon\frac{\D^s\times\RP^{r-1}}{\partial\D^s\times\RP^{r-1}}\to H_{r,s}/H_{r,s-1}
\]
is a homeomorphism. If $\RP^{r-1}_+$ denotes the disjoint union of $\RP^{r-1}$ and a point, we obtain the sequence of maps
\begin{equation}\label{eq:1}
H_{r,s}/H_{r,s-1}\approx\frac{\D^s\times\RP^{r-1}}{\partial\D^s\times\RP^{r-1}}\approx T(\varepsilon^s)\approx S^s\wedge\RP^{r-1}_+\simeq S^s\vee\Sigma^s\RP^{r-1},
\end{equation}
where $T(\varepsilon^s)$ is the Thom space of the trivial real vector bundle $\varepsilon^s$ of rank $s$ over $\RP^{r-1}$. The first three maps are homeomorphisms, and the last map is a homotopy equivalence.
\end{proof}

Let $q_0\colon H_{r,s}\to S^s\vee\Sigma^s\RP^{r-1}$ be the quotient map. The cofibre sequence gives the long exact sequence, with connecting homomorphism $\delta_0$,
\begin{multline}\label{eq:4}
\cdots\to\Ke^{-1}(S^s\vee\Sigma^s\RP^{r-1})\to\Ke^{-1}(H_{r,s})\xrightarrow{\ \kappa_0^*\ }\Ke^{-1}(H_{r,s-1})\xrightarrow{\ \delta_0\ }\\
\Ke^0(S^s\vee\Sigma^s\RP^{r-1})\xrightarrow{\ q_0^*\ }\Ke^0(H_{r,s})\xrightarrow{\ \kappa_0^*\ }\Ke^0(H_{r,s-1})\to\Ke^{-1}(S^s\vee\Sigma^s\RP^{r-1})\to\cdots,
\end{multline}
where $\Ke^{n}(S^s\vee\Sigma^s\RP^{r-1})\cong\Ke^n(S^s)\oplus\Ke^{n-s}(\RP^{r-1})$. The projection $p$ is a map of pairs $(H_{r,s},H_{r,s-1})\to(\RP^s,\RP^{s-1})$, inducing on quotients the projection $p_1$ of $S^s\vee\Sigma^s\RP^{r-1}$ onto $S^s$. This gives the commutative diagram of long exact sequences
\begin{equation}\label{eq:3}
\begin{tikzcd}[column sep=small]
\Ke^{m}(S^s)\arrow[r]\arrow[d,"p_1^*"]&\Ke^m(\RP^s)\arrow[r]\arrow[d,"p^*"]&\Ke^m(\RP^{s-1})\arrow[r,"\delta"]\arrow[d,"p^*"]&\Ke^{m+1}(S^s)\arrow[d,"p_1^*"]\\
\Ke^m(S^s\vee\Sigma^s\RP^{r-1})\arrow[r,"q_0^*"]&\Ke^m(H_{r,s})\arrow[r]&\Ke^m(H_{r,s-1})\arrow[r,"\delta_0"]&\Ke^{m+1}(S^s\vee\Sigma^s\RP^{r-1})
\end{tikzcd}
\end{equation}

\begin{lemma}\label{lem:delta0}
Let $s\geq2$ be even. Then $p^*\Ke^{-1}(\RP^{s-1})\cong\Z$ is a direct summand of $\Ke^{-1}(H_{r,s-1})$, and $\delta_0$ maps it onto $2\Ke^0(S^s)$.
\end{lemma}

\begin{proof}
By Lemma~\ref{lem:section}, applied to $s-1$, the map $p^*$ sends $\Ke^{-1}(\RP^{s-1})\cong\Z$ isomorphically onto a direct summand of $\Ke^{-1}(H_{r,s-1})$. Furthermore, $p_1$ restricts to the identity on the summand $S^s$ of $S^s\vee\Sigma^s\RP^{r-1}$. Hence, $p_1^*$ maps $\Ke^0(S^s)$ isomorphically onto the summand $\Ke^0(S^s)$ of $\Ke^0(S^s\vee\Sigma^s\RP^{r-1})$. Since $\delta\colon\Ke^{-1}(\RP^{s-1})\to\Ke^0(S^s)$ is multiplication by two, diagram~\eqref{eq:3} therefore shows that $\delta_0$ maps $p^*\Ke^{-1}(\RP^{s-1})$ onto $2\Ke^0(S^s)$.
\end{proof}

The following finiteness result is used in the proof of Lemma~\ref{lem:surj}.

\begin{lemma}\label{lem:finite}
Let $r=2k+1$ be odd. Then $\Ke^0(H_{r,s})$ is finite for every $s\geq0$.
\end{lemma}

\begin{proof}
We use induction on $s$. For $s=0$, we have $\Ke^0(H_{r,0})=\Ke^0(\RP^{2k})\cong\Z_{2^k}$. If $s$ is odd, then $\Ke^0(S^s\vee\Sigma^s\RP^{2k})\cong\Ke^{-1}(\RP^{2k})=0$. By sequence~\eqref{eq:4}, $\Ke^0(H_{r,s})$ then injects into $\Ke^0(H_{r,s-1})$. If $s$ is even, then $\Ke^0(S^s\vee\Sigma^s\RP^{2k})\cong\Z\oplus\Z_{2^k}$, and $\delta_0$ maps $p^*\Ke^{-1}(\RP^{s-1})$ onto $2\Ke^0(S^s)$ by Lemma~\ref{lem:delta0}. Hence, the cokernel of $\delta_0$ is finite, and $\Ke^0(H_{r,s})$ is an extension of a subgroup of $\Ke^0(H_{r,s-1})$ by a finite group.
\end{proof}

Next, we consider the product $M_{r,s}=\RP^r\times\RP^s$, so that $i\colon H_{r,s}\to M_{r,s}$ is the inclusion map. We write $x=\xi_r-1$ and $y=\xi_s-1$ in $\Ke^0(M_{r,s})$. Then $\alpha=i^*(x)$ and $\beta=i^*(y)$. By the K\"unneth theorem of Atiyah \cite{AtiyahK}, for each $n\in\Z_2$ there is an exact sequence
\[
0\to\bigoplus_{p+q=n}K^p(\RP^r)\otimes K^q(\RP^s)\to K^n(M_{r,s})\to\bigoplus_{p+q=n+1}\Tor\big(K^p(\RP^r),K^q(\RP^s)\big)\to0,
\]
where $p,q\in\Z_2$. The first map sends $a\otimes b$ to $\mathrm{pr}_1^*(a)\,\mathrm{pr}_2^*(b)$, where the product is taken in the $\Z_2$-graded ring $K^*(M_{r,s})$, and $\mathrm{pr}_1$ and $\mathrm{pr}_2$ are the projections of $M_{r,s}$ onto $\RP^r$ and $\RP^s$. The sequence is natural in both factors. For finite CW-complexes, it splits, though not naturally \cite{Bod}.

For $r$ odd, let $g_r\in\Ke^{-1}(M_{r,s})$ be the pull-back of a generator of $\Ke^{-1}(\RP^r)\cong\Z$ along $\mathrm{pr}_1$. Since $\mathrm{pr}_1$ has a section, $g_r$ has infinite order.

\begin{lemma}\label{lem:K0M}
Let $k=\lfloor r/2\rfloor$ and $2u\leq r$. Then the following hold.
\begin{enumerate}[label=\textup{(\roman*)}]
\item $\Ke^0(M_{r,2u})\cong\Z_{2^k}\oplus\Z_{2^u}\oplus\Z_{2^u}$, generated by $x$, $y$ and $xy$.
\item If $r$ is odd, then $\Ke^{-1}(M_{r,2u})=\Z\,g_r\oplus T$, where the torsion subgroup $T$ is isomorphic to $\Z_{2^u}\oplus\Z_{2^u}$.
\end{enumerate}
\end{lemma}

\begin{proof}
Since $K^{-1}(\RP^{2u})=0$ and $K^{-1}(\RP^r)$ is free, we have $K^0(M_{r,2u})=K^0(\RP^r)\otimes K^0(\RP^{2u})$. Since $u\leq k$, $\Z_{2^k}\otimes\Z_{2^u}\cong\Z_{2^u}$. Hence, $\Ke^0(M_{r,2u})\cong\Z_{2^k}\oplus\Z_{2^u}\oplus\Z_{2^u}$, generated by $x$, $y$ and $xy$. Next, let $r$ be odd. Then the K\"unneth sequence for $n=-1$ becomes
\[
0\to K^{-1}(\RP^r)\otimes K^0(\RP^{2u})\to K^{-1}(M_{r,2u})\to\Tor\big(K^0(\RP^r),K^0(\RP^{2u})\big)\to0.
\]
Here, the left-hand term is isomorphic to $\Z\oplus\Z_{2^u}$, where the summand $\Z$ maps onto $\Z\,g_r$, and the right-hand term is isomorphic to $\Z_{2^u}$. Since the sequence splits, we get $\Ke^{-1}(M_{r,2u})=\Z\,g_r\oplus T$ with $T\cong\Z_{2^u}\oplus\Z_{2^u}$.
\end{proof}

Let $\kappa_1\colon M_{r,s-1}\to M_{r,s}$ be the inclusion. The following lemma is used in the proofs of Lemmas~\ref{lem:surj} and~\ref{lem:split}.

\begin{lemma}\label{lem:KM}
Let $r=2k+1$ and $0\leq u\leq k$. Then the restriction $\kappa_1^*\colon\Ke^{-1}(M_{r,2u+1})\to\Ke^{-1}(M_{r,2u})$ has a section.
\end{lemma}

\begin{proof}
Since $K^{-1}(\RP^{2u})=0$, restriction induces the following map of K\"unneth sequences.
\[
\begin{tikzcd}[column sep=tiny,row sep=large]
0\arrow[r]&{\begin{array}{c}K^{-1}(\RP^r)\otimes K^0(\RP^{2u+1})\\\oplus\\K^0(\RP^r)\otimes K^{-1}(\RP^{2u+1})\end{array}}\arrow[r]\arrow[d,"\phi"]&\Ke^{-1}(M_{r,2u+1})\arrow[r]\arrow[d,"\kappa_1^*"]&\Tor\big(K^0(\RP^r),K^0(\RP^{2u+1})\big)\arrow[r]\arrow[d,"\psi"]&0\\
0\arrow[r]&K^{-1}(\RP^r)\otimes K^0(\RP^{2u})\arrow[r]&\Ke^{-1}(M_{r,2u})\arrow[r]&\Tor\big(K^0(\RP^r),K^0(\RP^{2u})\big)\arrow[r]&0
\end{tikzcd}
\]
As $K^0(\RP^{2u+1})\to K^0(\RP^{2u})$ is an isomorphism, $\phi$ is the projection onto the first summand followed by an isomorphism, and
\[
\psi\colon\Tor\big(K^0(\RP^r),K^0(\RP^{2u+1})\big)\cong\Z_{2^u}\to\Tor\big(K^0(\RP^r),K^0(\RP^{2u})\big)\cong\Z_{2^u}
\]
is an isomorphism. Let $\nu_1\colon\Tor\big(K^0(\RP^r),K^0(\RP^{2u+1})\big)\to\Ke^{-1}(M_{r,2u+1})$ be a splitting of the top row \cite{Bod}. Then
\[
\nu_0=\kappa_1^*\circ\nu_1\circ\psi^{-1}\colon\Tor\big(K^0(\RP^r),K^0(\RP^{2u})\big)\to\Ke^{-1}(M_{r,2u})
\]
splits the bottom row, and with respect to these splittings $\kappa_1^*$ is the sum of $\phi$ and $\psi$. Since $\phi$ has a section and $\psi$ is an isomorphism, $\kappa_1^*$ has a section.
\end{proof}

As in~\eqref{eq:1}, we have
\[
M_{r,s}/M_{r,s-1}\approx\frac{\D^s\times\RP^r}{\partial\D^s\times\RP^r}\simeq S^s\vee\Sigma^s\RP^r.
\]
Let $q_1\colon M_{r,s}\to S^s\vee\Sigma^s\RP^r$ be the quotient map. The cofibre sequence $M_{r,s-1}\hookrightarrow M_{r,s}\to S^s\vee\Sigma^s\RP^r$ gives a long exact sequence in $K$-theory, as in~\eqref{eq:4}. We denote its connecting homomorphism by $\delta_1\colon\Ke^{-1}(M_{r,s-1})\to\Ke^0(S^s\vee\Sigma^s\RP^r)$. Let $g\in\Ke^0(S^2)$ be the Bott class, so that $g^u$ generates $\Ke^0(S^{2u})\cong\Z$.

\begin{lemma}\label{lem:imqM}
Let $s=2u\geq2$. Then $q_1^*(g^u)=y^u$, and the image of $q_1^*$ is $\Z_2\oplus\Z_2$, generated by $y^u$ and $y^ux$.
\end{lemma}

\begin{proof}
The image of $q_1^*$ is the kernel of $\kappa_1^*\colon\Ke^0(M_{r,2u})\to\Ke^0(M_{r,2u-1})$. Since $K^{-1}(\RP^{2u})=0$ and $K^{-1}(\RP^r)$ is free, the K\"unneth theorem shows that $\kappa_1^*$ is the map $K^0(\RP^r)\otimes K^0(\RP^{2u})\to K^0(\RP^r)\otimes K^0(\RP^{2u-1})\subset K^0(M_{r,2u-1})$ induced by restriction. The kernel of $\Ke^0(\RP^{2u})\to\Ke^0(\RP^{2u-1})$ is $\Z_2$, generated by $(\xi_{2u}-1)^u$. Hence, the kernel of $\kappa_1^*$ is $\Z_2\oplus\Z_2$, generated by $y^u$ and $y^ux$.

Let $\theta\colon M_{r,2u}\to\RP^{2u}$ be the projection, and let $c\colon\RP^{2u}\to S^{2u}$ be the collapsing map. Then the square
\[
\begin{tikzcd}
M_{r,2u}\arrow[r,"q_1"]\arrow[d,"\theta"']&S^{2u}\vee\Sigma^{2u}\RP^r\arrow[d,"\mathrm{pr}"]\\
\RP^{2u}\arrow[r,"c"]&S^{2u}
\end{tikzcd}
\]
commutes, where $\mathrm{pr}$ is the projection onto $S^{2u}$. As noted at the beginning of this section, $c^*(g^u)$ generates the kernel of $\Ke^0(\RP^{2u})\to\Ke^0(\RP^{2u-1})$, so $c^*(g^u)=(\xi_{2u}-1)^u$. Hence, $q_1^*(\mathrm{pr}^*g^u)=\theta^*c^*(g^u)=y^u$. Here, we identify $g^u$ with $\mathrm{pr}^*g^u\in\Ke^0(S^{2u}\vee\Sigma^{2u}\RP^r)$.
\end{proof}

We shall now compare the two cofibre sequences. The inclusion $i$ is a map of pairs from $(H_{r,s},H_{r,s-1})$ to $(M_{r,s},M_{r,s-1})$. It therefore induces a map between the quotients. Over each point of $\RP^s$, the fibre $\RP^{r-1}$ of $H_{r,s}$ is a linearly embedded subspace of the fibre $\RP^r$ of $M_{r,s}$. Since $\D^s$ is contractible, the induced map between the quotients in~\eqref{eq:1} is therefore homotopic to the map induced by a fixed linear embedding $\RP^{r-1}\subset\RP^r$. Hence, we obtain the commutative diagram of long exact sequences
\begin{equation}\label{eq:ladder}
\begin{tikzcd}[column sep=small]
\cdots\arrow[r]&\Ke^n(S^s\vee\Sigma^s\RP^r)\arrow[r,"q_1^*"]\arrow[d,"\rho"]&\Ke^n(M_{r,s})\arrow[r,"\kappa_1^*"]\arrow[d,"i^*"]&\Ke^n(M_{r,s-1})\arrow[r,"\delta_1"]\arrow[d,"i^*"]&\Ke^{n+1}(S^s\vee\Sigma^s\RP^r)\arrow[r]\arrow[d,"\rho"]&\cdots\\
\cdots\arrow[r]&\Ke^n(S^s\vee\Sigma^s\RP^{r-1})\arrow[r,"q_0^*"]&\Ke^n(H_{r,s})\arrow[r,"\kappa_0^*"]&\Ke^n(H_{r,s-1})\arrow[r,"\delta_0"]&\Ke^{n+1}(S^s\vee\Sigma^s\RP^{r-1})\arrow[r]&\cdots
\end{tikzcd}
\end{equation}
whose bottom row is sequence~\eqref{eq:4}. The map $\rho$ is the identity on $\Ke^n(S^s)$ and the $s$-fold suspension of the restriction from $\RP^r$ to $\RP^{r-1}$ on the other summand.

\begin{proposition}\label{prop:q1}
Let $s=2u\geq2$. Then $q_0^*(g^u)=\beta^u$, and the image of $q_0^*$ is generated by $\beta^u$ and $\beta^u\alpha$.
\end{proposition}

\begin{proof}
The map $\rho$ in diagram~\eqref{eq:ladder} is the identity on $\Ke^0(S^{2u})$ and is surjective. Hence, by Lemma~\ref{lem:imqM}, $q_0^*(g^u)=q_0^*(\rho(g^u))=i^*q_1^*(g^u)=\beta^u$, and the image of $q_0^*$, which equals the image of $q_0^*\circ\rho=i^*\circ q_1^*$, is generated by $\beta^u$ and $\beta^u\alpha$.
\end{proof}

In the next lemma, we show that $\beta^u$ and $\beta^u\alpha$ are non-zero under the assumption that $i^*$ is surjective on $\Ke^{-1}(H_{r,2u-1})$. This assumption is verified in Lemma~\ref{lem:surj} when $r$ is odd, and in the proof of Theorem~\ref{thm:even} when $r$ is even.

\begin{lemma}\label{lem:nonzero}
Let $s=2u\geq2$, and assume that either $r$ is odd, or $r=2k\geq4$. If $i^*\colon\Ke^{-1}(M_{r,2u-1})\to\Ke^{-1}(H_{r,2u-1})$ is surjective, then the image of $q_0^*\colon\Ke^0(S^{2u}\vee\Sigma^{2u}\RP^{r-1})\to\Ke^0(H_{r,2u})$ is isomorphic to $\Z_2\oplus\Z_2$, generated by $\beta^u$ and $\beta^u\alpha$. In particular, $\beta^u\neq0$ and $\beta^u\alpha\neq0$.
\end{lemma}

\begin{proof}
By Proposition~\ref{prop:q1} and Lemma~\ref{lem:imqM}, it is enough to show that $i^*$ is injective on $\mathrm{im}\,q_1^*$. Suppose that $i^*q_1^*(z)=0$. By diagram~\eqref{eq:ladder}, $q_0^*(\rho(z))=0$, so $\rho(z)\in\mathrm{im}\,\delta_0$. Since $i^*\colon\Ke^{-1}(M_{r,2u-1})\to\Ke^{-1}(H_{r,2u-1})$ is surjective and $\delta_0\circ i^*=\rho\circ\delta_1$, we have $\mathrm{im}\,\delta_0=\rho(\mathrm{im}\,\delta_1)$. Hence, $z\in\mathrm{im}\,\delta_1+\ker\rho$, and so $q_1^*(z)\in q_1^*(\ker\rho)$. Thus, we need to show that $q_1^*(\ker\rho)=0$.

By diagram~\eqref{eq:ladder}, $\ker\rho$ is the kernel of the restriction map $\Ke^0(\Sigma^{2u}\RP^r)\to\Ke^0(\Sigma^{2u}\RP^{r-1})$. If $r$ is odd, the restriction map is an isomorphism $\Z_{2^k}\to\Z_{2^k}$. Hence, $\ker\rho=0$, and so $q_1^*(\ker\rho)=0$. Next, let $r=2k\geq4$. Then the restriction map is the surjection $\Z_{2^k}\to\Z_{2^{k-1}}$, so $\ker\rho=2^{k-1}\Ke^0(\Sigma^{2u}\RP^r)$. Since $k\geq2$, every element of $\ker\rho$ is of the form $2w$ with $w\in\Ke^0(\Sigma^{2u}\RP^r)$. The element $q_1^*(w)$ lies in the image of $q_1^*$, which is $\Z_2\oplus\Z_2$ (Lemma~\ref{lem:imqM}). So $q_1^*(2w)=2q_1^*(w)=0$, and hence $q_1^*(\ker\rho)=0$.
\end{proof}

The conclusion of Lemma~\ref{lem:nonzero} fails for $r=s=2$. In fact, $\beta\alpha=0$ in $\Ke^0(H_{2,2})$ (Proposition~\ref{prop:22}).

\begin{lemma}\label{lem:surj}
Let $r=2k+1$. For every $s\geq0$, the map $i^*\colon\Ke^{-1}(M_{r,s})\to\Ke^{-1}(H_{r,s})$ is surjective and maps the torsion subgroup onto the torsion subgroup.
\end{lemma}

\begin{proof}
We use induction on $s$. The case $s=0$ is trivial, since $\Ke^{-1}(\RP^{2k})=0$. Throughout the proof, we use the diagram~\eqref{eq:ladder} with $n=-1$.

Let $s=2u\geq2$. Since $\Ke^{-1}(S^{2u}\vee\Sigma^{2u}\RP^{2k})=0$, the restriction $\kappa_0^*\colon\Ke^{-1}(H_{r,2u})\to\Ke^{-1}(H_{r,2u-1})$ is injective. Let $h\in\Ke^{-1}(H_{r,2u})$. By induction, $\kappa_0^*(h)=i^*(m')$ for some $m'\in\Ke^{-1}(M_{r,2u-1})$, and $m'$ can be chosen to be torsion if $h$ is torsion. We have $\rho(\delta_1(m'))=\delta_0(\kappa_0^*(h))=0$. Since $\Ke^0(\RP^r)\to\Ke^0(\RP^{2k})$ is an isomorphism, $\rho$ is injective in this degree. Hence, $\delta_1(m')=0$, and $m'=\kappa_1^*(w)$ for some $w\in\Ke^{-1}(M_{r,2u})$. Then $\kappa_0^*(i^*(w))=i^*\kappa_1^*(w)=\kappa_0^*(h)$. Since $\kappa_0^*$ is injective, $h=i^*(w)$. If $h$ is torsion, write $w=n\,g_r+t$ with $t\in T$ (Lemma~\ref{lem:K0M}). Note that $\kappa_1^*(g_r)=g_r\in\Ke^{-1}(M_{r,2u-1})$, which has infinite order. Since $m'=n\,g_r+\kappa_1^*(t)$ is torsion and $\kappa_1^*(t)$ is torsion, we get $n=0$, so $w\in T$.

Let $s=2u+1$ and $h\in\Ke^{-1}(H_{r,2u+1})$. By induction, $\kappa_0^*(h)=i^*(m)$ for some $m\in\Ke^{-1}(M_{r,2u})$, torsion if $h$ is. By Lemma~\ref{lem:KM}, the map $\kappa_1^*$ has a section $\sigma\colon\Ke^{-1}(M_{r,2u})\to\Ke^{-1}(M_{r,2u+1})$. Then $h-i^*\sigma(m)$ lies in the image of $q_0^*$. In this degree, $\rho$ is an isomorphism by diagram~\eqref{eq:ladder}, since $\Ke^0(\RP^r)\to\Ke^0(\RP^{2k})$ is an isomorphism. Hence
\[
h-i^*\sigma(m)=q_0^*(\rho(v))=i^*q_1^*(v)
\]
for some $v$, and so $h=i^*(\sigma(m)+q_1^*(v))$. Now suppose that $h$ is torsion. Then $m$ and $\sigma(m)$ are torsion. Hence, $q_0^*(\rho(v))$ is torsion. The kernel of $q_0^*$ is the image of $\Ke^{-2}(H_{r,2u})\cong\Ke^0(H_{r,2u})$, which is finite by Lemma~\ref{lem:finite}. So $\rho(v)$ is torsion. Since $\rho$ is an isomorphism, $v$ and $q_1^*(v)$ are torsion. Thus, $\sigma(m)+q_1^*(v)$ is torsion.
\end{proof}

The next lemma gives a section of the restriction $\kappa_0^*$ on $\Ke^{-1}$. It is used in the proof of Theorem~\ref{thm:odd}.

\begin{lemma}\label{lem:split}
Let $r=2k+1$ and $0\leq u\leq k$. If $\Ke^{-1}(H_{r,2u})\cong\Z_{2^u}$, then the restriction $\kappa_0^*\colon\Ke^{-1}(H_{r,2u+1})\to\Ke^{-1}(H_{r,2u})$ has a section.
\end{lemma}

\begin{proof}
Consider the commutative square
\[
\begin{tikzcd}
\Ke^{-1}(M_{r,2u+1})\arrow[r,"\kappa_1^*"]\arrow[d,"i^*"']&\Ke^{-1}(M_{r,2u})\arrow[d,"i^*"]\\
\Ke^{-1}(H_{r,2u+1})\arrow[r,"\kappa_0^*"]&\Ke^{-1}(H_{r,2u})
\end{tikzcd}
\]
By Lemma~\ref{lem:KM}, the top map has a section $\sigma\colon\Ke^{-1}(M_{r,2u})\to\Ke^{-1}(M_{r,2u+1})$. Let $T\cong\Z_{2^u}\oplus\Z_{2^u}$ be the torsion subgroup of $\Ke^{-1}(M_{r,2u})$ (Lemma~\ref{lem:K0M}). By Lemma~\ref{lem:surj}, the right-hand map sends $T$ onto $\Ke^{-1}(H_{r,2u})\cong\Z_{2^u}$. Since $2^uT=0$, it has a section $\tau$ with values in $T$. Put $\sigma_0=i^*\circ\sigma\circ\tau$. Then
\[
\kappa_0^*\circ\sigma_0=i^*\circ\kappa_1^*\circ\sigma\circ\tau=\mathrm{id}.
\]
\end{proof}

\section{Mod-2 \texorpdfstring{$K$}{K}-groups of \texorpdfstring{$H_{r,s}$}{H(r,s)}}\label{sec:mod2}

Let $X$ be a finite CW-complex. We use the Atiyah--Hirzebruch spectral sequence for mod-2 complex $K$-theory (see \cite{ArakiToda} and \cite[Theorem~(3.11)]{FujiiKU}). It converges to $\Ke^*(X;\Z_2)$, and its $E_2$-term is $E_2^{p,q}\cong\widetilde{H}^p(X;\Ke^q(\RP^2))$. Since $\Ke^0(\RP^2)\cong\Z_2$ and $\Ke^{-1}(\RP^2)=0$, we have $E_2^{p,q}\cong\widetilde{H}^p(X;\Z_2)$ for $q$ even, and $E_2^{p,q}=0$ for $q$ odd. Hence, the differentials $d_\ell$ vanish for $\ell$ even. The first differential that can be non-zero is
\[
d_3=\Sq^3+\Sq^2\Sq^1
\]
(see \cite[Theorem~(3.11)]{FujiiKU}). It is a derivation, and the $E_4$-page is the cohomology of $H^*(X;\Z_2)$ with respect to $d_3$. Moreover, $E_\infty^{p,q}$ is the associated graded group of $\Ke^{p+q}(X;\Z_2)$, and we refer to $p+q$ as the total degree. By periodicity, we enumerate the terms $E_\ell^{p,q}$ with $p+q=0$ or $1$.

For $j\in\Z_2$, there is also the K\"unneth relation
\begin{equation}\label{eq:uct}
0\to\Ke^{j}(X)\otimes\Z_2\to\Ke^j(X;\Z_2)\to\Tor(\Ke^{j+1}(X),\Z_2)\to0
\end{equation}
(see \cite[Cor.~2.8]{ArakiToda}).

We first consider $\RP^n$, $n\geq2$. From the sequence~\eqref{eq:uct} and the $K$-groups of $\RP^n$ recalled in Section~\ref{sec:cof}, we obtain
\[
\Ke^0(\RP^n;\Z_2)=\Z_2,\qquad\Ke^{-1}(\RP^n;\Z_2)=\begin{cases}\Z_2,&n\text{ even},\\\Z_2\oplus\Z_2,&n\text{ odd}.\end{cases}
\]

\begin{lemma}\label{lem:RPn}
Let $n\geq2$, and let $t$ be the generator of $H^1(\RP^n;\Z_2)$. In the mod-2 Atiyah--Hirzebruch spectral sequence of $\RP^n$, the $E_4$-page has the following basis.
\[
\renewcommand{\arraystretch}{1.3}
\begin{array}{|l|l|l|}
\hline
&\text{total degree }0&\text{total degree }1\\
\hline
n\text{ even}&t^2&t^{n-1}\\
n\text{ odd}&t^2&t^{n-2},\ t^n\\
\hline
\end{array}
\]
Moreover, the spectral sequence collapses at the $E_4$-page.
\end{lemma}

\begin{proof}
A direct computation of $\Sq^3+\Sq^2\Sq^1$ gives $d_3(t^m)=t^{m+3}$ for $m$ odd, and $d_3(t^m)=0$ for $m$ even. The description of the $E_4$-page follows. In each total degree, its dimension equals that of the corresponding mod-2 $K$-group of $\RP^n$. Hence, the differentials $d_\ell$, $\ell\geq4$, vanish.
\end{proof}

Next, we consider $H_{r,s}$. Let $a$ and $b$ be the pull-backs of the generators of $H^1(\RP^s;\Z_2)$ and $H^1(\RP^r;\Z_2)$ under the projections of $H_{r,s}$ onto $\RP^s$ and $\RP^r$, respectively. Let $\lambda=i^*\xi_r$ be the tautological line bundle over $H_{r,s}$, so that $w_1(\lambda)=b$, and let $\lambda^\perp$ be its orthogonal complement in $p^*(\xi_s^\perp\oplus\varepsilon^{r-s})$. Since $H_{r,s}=\mathbb{P}(\xi_s^\perp\oplus\varepsilon^{r-s})$, the Leray--Hirsch theorem (see \cite[Chapter~17]{Hus}) shows that the monomials $a^ib^j$ with $i\leq s$ and $j<r$ form a basis of $H^*(H_{r,s};\Z_2)$. Since $w(\xi_s^\perp)=(1+a)^{-1}$, we have $w(\lambda^\perp)=(1+a)^{-1}(1+b)^{-1}$. As $\lambda^\perp$ has rank $r-1$, we have $w_r(\lambda^\perp)=0$. Since $a^{s+1}=0$, the degree $r$ part of $(1+a)^{-1}(1+b)^{-1}$ is $\sum_{i=0}^{s}a^ib^{r-i}$. Hence,
\[
b^r+ab^{r-1}+a^2b^{r-2}+\cdots+a^sb^{r-s}=0.
\]
Using this relation and $a^{s+1}=0$, every monomial in $a$ and $b$ is a linear combination of the monomials $a^ib^j$ with $i\leq s$ and $j<r$. Since these monomials form a basis, we get
\[
H^*(H_{r,s};\Z_2)=\Z_2[a,b]\big/\big(a^{s+1},\ b^r+ab^{r-1}+a^2b^{r-2}+\cdots+a^sb^{r-s}\big).
\]
Note that $b^{r+1}=0$, since $b$ is pulled back from $\RP^r$.

We also recall the first Stiefel--Whitney class of $H_{r,s}$. The tangent bundle of $H_{r,s}$ is $p^*T\RP^s\oplus\Hom(\lambda,\lambda^\perp)$, where the second summand is the tangent bundle along the fibres (see the fibrewise analogue of \cite[Lemma~4.4]{MS}). We have $w_1(T\RP^s)=(s+1)a$ and $\Hom(\lambda,\lambda^\perp)\cong\lambda\otimes\lambda^\perp$, and $w_1(\lambda^\perp)=a+b$. Hence,
\[
w_1(H_{r,s})=(s+1)a+(r-1)b+(a+b)=sa+rb.
\]
In particular, for $r\geq2$, the manifold $H_{r,s}$ is orientable if and only if $r$ and $s$ are both even.

Since $d_3$ is a derivation and $d_3(t)=t^4$, we have
\[
d_3(a^ib^j)=j\,a^ib^{j+3}+i\,a^{i+3}b^j.
\]

Since $H_{r,0}\approx\RP^{r-1}$ and $H_{1,1}\approx\RP^1$, we assume below that $s\geq1$ and $(r,s)\neq(1,1)$.

\begin{proposition}\label{prop:E4}
Let $s\geq1$ and $(r,s)\neq(1,1)$. In the mod-2 Atiyah--Hirzebruch spectral sequence of $H_{r,s}$, the $E_4$-page has the following basis.
\[
\renewcommand{\arraystretch}{1.3}\setlength{\arraycolsep}{2.5pt}
\begin{array}{|l|l|l|}
\hline
&\text{total degree }0&\text{total degree }1\\
\hline
r\text{ odd},\ s\text{ even}&a^2,\ b^2,\ a^2b^2,\ a^{s-1}b^{r-2}&a^{s-1},\ b^{r-2},\ a^{s-1}b^2,\ a^2b^{r-2}\\
r\text{ odd},\ s=1&b^2,\ ab^{r-2}&a,\ b^{r-2},\ ab^2\\
r\text{ odd},\ s\geq3\text{ odd}&a^2,\,b^2,\,a^2b^2,\,a^{s-2}b^{r-2},\,a^sb^{r-2}&a^s,\,a^{s-2},\,b^{r-2},\,a^sb^2,\,a^{s-2}b^2,\,a^2b^{r-2}\\
\hline
r=s=2&a^2,\ ab&a,\ b,\ a^2b\\
r=2,\ s=1&ab&a,\ b\\
r\geq4\text{ even},\ s\text{ even}&a^2,\ b^2,\ a^2b^2&a^{s-1},\ a^{s-1}b^2,\ a^sb^{r-3},\ b^{r-1}\\
r\geq4\text{ even},\ s=1&b^2,\ ab^{r-3}&a,\ ab^2,\ b^{r-1}\\
r\geq4\text{ even},\ s\geq3\text{ odd}&a^2,\ b^2,\ a^2b^2,\ a^sb^{r-3}&a^{s-2},\ a^{s-2}b^2,\ b^{r-1},\ a^s,\ a^sb^2\\
\hline
\end{array}
\]
Moreover, the spectral sequence collapses at the $E_4$-page.
\end{proposition}

\begin{proof}
The proof is by induction on $s$. For $s=0$, we have $H_{r,0}\approx\RP^{r-1}$, and Lemma~\ref{lem:RPn} applies for $r\geq3$. For $r=2$, we have $H_{2,0}\approx\RP^1$, and the claim is clear. We prove the following two cases:
\begin{enumerate}[label=\textup{(\roman*)}]
\item $r\geq4$ even and $s\geq3$ odd;
\item $r$ odd and $s\geq4$ even.
\end{enumerate}
The other cases are proved in the same way, using the case $s-1$. For a space $X$, let $E_4(X)$ denote the $d_3$-cohomology of $\widetilde H^*(X;\Z_2)$.

The restriction $\kappa_0^*\colon\widetilde H^*(H_{r,s};\Z_2)\to\widetilde H^*(H_{r,s-1};\Z_2)$ is surjective and commutes with $d_3$. Its kernel $A$ has basis $a^sb^j$, $0\leq j\leq r-1$. Multiplying the relation in the cohomology ring by $a^s$ gives $a^sb^j=0$ for $j\geq r$. Hence,
\[
d_3(a^sb^j)=j\,a^sb^{j+3}.
\]
The short exact sequence $0\to A\to\widetilde H^*(H_{r,s};\Z_2)\to\widetilde H^*(H_{r,s-1};\Z_2)\to0$ gives the long exact sequence
\[
\cdots\to H^m(A)\to E_4^m(H_{r,s})\xrightarrow{\ \kappa_0^*\ }E_4^m(H_{r,s-1})\xrightarrow{\ \partial\ }H^{m+3}(A)\to\cdots.
\]
The map $\partial$ is computed by applying $d_3$ to a lift in $H^*(H_{r,s};\Z_2)$.

\medskip\noindent\emph{Case \textup{(i)}.} The $d_3$-cycles in $A$ are $a^sb^j$ with $j$ even or $j\geq r-3$, and the $d_3$-boundaries are $a^sb^j$ with $j$ even and $4\leq j\leq r-2$. So $H(A)$ has basis $a^s$, $a^sb^2$, $a^sb^{r-3}$, $a^sb^{r-1}$. By the induction hypothesis, $E_4(H_{r,s-1})$ has basis
\[
a^2,\ b^2,\ a^2b^2,\ a^{s-2},\ a^{s-2}b^2,\ b^{r-1},\ a^{s-1}b^{r-3}.
\]
Except for $a^{s-1}b^{r-3}$, each of these monomials is a $d_3$-cycle in $H^*(H_{r,s};\Z_2)$, because $a^{s+1}=0$ and $b^{r+1}=0$. So $\partial$ vanishes on them. For the remaining monomial, the relation in the cohomology ring gives
\[
\partial(a^{s-1}b^{r-3})=d_3(a^{s-1}b^{r-3})=a^{s-1}b^r=a^sb^{r-1}.
\]
Hence, the kernel of $\partial$ is spanned by the first six monomials above. The cokernel of $\partial$ is spanned by $a^s$, $a^sb^2$, $a^sb^{r-3}$. By exactness, $E_4(H_{r,s})$ has basis
\[
a^2,\ b^2,\ a^2b^2,\ a^{s-2},\ a^{s-2}b^2,\ b^{r-1},\ a^s,\ a^sb^2,\ a^sb^{r-3}.
\]
Since $r+s$ is odd, the monomials of even degree are $a^2$, $b^2$, $a^2b^2$, $a^sb^{r-3}$. They have total degree $0$, and the remaining classes have total degree $1$. This is the row of the table for $r\geq4$ even and $s\geq3$ odd.

\medskip\noindent\emph{Case \textup{(ii)}.} The $d_3$-cycles in $A$ are $a^sb^j$ with $j$ even or $j=r-2$, and the $d_3$-boundaries are $a^sb^j$ with $j$ even and $4\leq j\leq r-1$. So $H(A)$ has basis $a^s$, $a^sb^2$, $a^sb^{r-2}$. By the induction hypothesis, $E_4(H_{r,s-1})$ has basis
\[
a^2,\ b^2,\ a^2b^2,\ a^{s-3}b^{r-2},\ a^{s-1}b^{r-2},\ a^{s-1},\ a^{s-3},\ b^{r-2},\ a^{s-1}b^2,\ a^{s-3}b^2,\ a^2b^{r-2}.
\]
Since $s-3$ is odd and $b^{r+1}=0$, we get $\partial(a^{s-3})=a^s$, $\partial(a^{s-3}b^2)=a^sb^2$ and $\partial(a^{s-3}b^{r-2})=a^sb^{r-2}$, and $\partial$ vanishes on the other monomials. Hence, $\partial$ is surjective, and $E_4(H_{r,s})$ has basis
\[
a^2,\ b^2,\ a^2b^2,\ a^{s-1}b^{r-2},\ a^{s-1},\ b^{r-2},\ a^{s-1}b^2,\ a^2b^{r-2}.
\]
The first four have even degree, and hence total degree $0$. This is the row of the table for $r$ odd and $s$ even.

\medskip
Next, we show that the differentials $d_\ell$, $\ell\geq4$, vanish. In case (ii), and in case (i) apart from $a^sb^{r-3}$, every basis element of the $E_4$-page is a product of classes pulled back from $\RP^s$ and $\RP^r$. On these, the higher differentials vanish by Lemma~\ref{lem:RPn}, naturality and multiplicativity (see \cite[\S6]{ArakiTodaII} and \cite[Theorem~(3.11)]{FujiiKU}). On $a^sb^{r-3}$, they vanish for dimensional reasons.
\end{proof}

Counting the basis elements of the $E_4$-page, we obtain the following.

\begin{theorem}\label{thm:mod2}
For $i=0,1$, the dimension of the $\Z_2$-vector space $\Ke^{-i}(H_{r,s};\Z_2)$ is as follows.
\[
\renewcommand{\arraystretch}{1.3}
\begin{array}{|l|cc|cc|cc|cc|}
\hline
&\multicolumn{2}{c|}{s=0}&\multicolumn{2}{c|}{s=1}&\multicolumn{2}{c|}{s\geq2\text{ even}}&\multicolumn{2}{c|}{s\geq3\text{ odd}}\\
&i=0&i=1&i=0&i=1&i=0&i=1&i=0&i=1\\
\hline
r>1\text{ odd}&1&1&2&3&4&4&5&6\\
r=2&0&1&1&2&2&3&\text{--}&\text{--}\\
r\geq4\text{ even}&1&2&2&3&3&4&4&5\\
\hline
\end{array}
\]
For $r=2$, the column $s\geq2$ even refers to $s=2$.
\end{theorem}

\section{Proofs of the main results}\label{sec:proofs}

In this section, we prove our main results. To determine the number of cyclic summands, we use Theorem~\ref{thm:mod2} together with the K\"unneth relation~\eqref{eq:uct}.

\begin{proof}[Proof of Theorem~\ref{thm:odd}]

Let $r=2k+1$. We use induction on $s$. For $s=0$, the result is known, since $H_{r,0}=\RP^{2k}$ \cite{Adams}.

\medskip\noindent\emph{Case $s=2u$.} Consider the long exact sequence~\eqref{eq:4}. By the induction hypothesis,
\[
\Ke^0(H_{r,2u-1})\cong\Z_{2^{u-1}}\oplus\Z_{2^{u-1}}\oplus\Z_{2^k},\qquad\Ke^{-1}(H_{r,2u-1})\cong\Z\oplus\Z_{2^{u-1}}\oplus\Z_{2^k},
\]
and $\Ke^0(H_{r,2u-1})$ is generated by $\beta$, $\beta\alpha$ and $\alpha$. These classes are defined on $H_{r,2u}$. Hence, $\kappa_0^*$ is surjective on $\Ke^0$, and sequence~\eqref{eq:4} gives the exact sequence
\[
0\to\mathrm{im}\,q_0^*\to\Ke^0(H_{r,2u})\xrightarrow{\ \kappa_0^*\ }\Ke^0(H_{r,2u-1})\to0.
\]
By Lemmas~\ref{lem:surj} and~\ref{lem:nonzero}, $\mathrm{im}\,q_0^*\cong\Z_2\oplus\Z_2$, generated by $\beta^u$ and $\beta^u\alpha$. Since $\beta^2=-2\beta$, we have $\beta^u=(-2)^{u-1}\beta$ and $\beta^u\alpha=(-2)^{u-1}\beta\alpha$. Hence, $\Ke^0(H_{r,2u})$ is generated by $\beta$, $\beta\alpha$ and $\alpha$, and its order is $2^{2u+k}$. On the other hand, $2^u\beta=0$, $2^u\beta\alpha=0$ and $2^k\alpha=0$, since these relations hold in $\Ke^0(\RP^{2u})$ and $\Ke^0(\RP^r)$. Therefore, $\Ke^0(H_{r,2u})\cong\Z_{2^u}\oplus\Z_{2^u}\oplus\Z_{2^k}$.

Next, we compute $\Ke^{-1}(H_{r,2u})$. Since $\Ke^{-1}(S^{2u}\vee\Sigma^{2u}\RP^{r-1})=0$, sequence~\eqref{eq:4} gives the exact sequence
\[
0\to\Ke^{-1}(H_{r,2u})\xrightarrow{\ \kappa_0^*\ }\Ke^{-1}(H_{r,2u-1})\xrightarrow{\ \delta_0\ }\Ke^0(S^{2u})\oplus\Ke^0(\Sigma^{2u}\RP^{r-1})\xrightarrow{\ q_0^*\ }\Ke^0(H_{r,2u}).
\]
Here, $\Ke^{-1}(H_{r,2u-1})\cong\Z\oplus\Z_{2^{u-1}}\oplus\Z_{2^k}$, and $\Ke^0(S^{2u})\oplus\Ke^0(\Sigma^{2u}\RP^{r-1})\cong\Z\oplus\Z_{2^k}$. By Lemma~\ref{lem:section}, the summand $\Z$ of $\Ke^{-1}(H_{r,2u-1})$ can be taken to be $p^*\Ke^{-1}(\RP^{2u-1})$. By Lemma~\ref{lem:delta0}, $\delta_0$ maps this summand onto twice the summand $\Ke^0(S^{2u})\cong\Z$ of the target. The torsion subgroup $\Z_{2^{u-1}}\oplus\Z_{2^k}$ of $\Ke^{-1}(H_{r,2u-1})$ maps into the torsion summand $\Ke^0(\Sigma^{2u}\RP^{r-1})\cong\Z_{2^k}$. Since $\coker\delta_0=\mathrm{im}\,q_0^*\cong\Z_2\oplus\Z_2$, the image of the torsion subgroup has index two in $\Z_{2^k}$. Hence, $\Ke^{-1}(H_{r,2u})\cong\ker\delta_0$ has order $2^u$. By Theorem~\ref{thm:mod2} and the K\"unneth relation~\eqref{eq:uct}, $\Ke^{-1}(H_{r,2u})$ is cyclic. Hence, $\Ke^{-1}(H_{r,2u})\cong\Z_{2^u}$.

\medskip\noindent\emph{Case $s=2u+1$.} Consider the long exact sequence~\eqref{eq:4}. By the induction hypothesis,
\[
\Ke^0(H_{r,2u})\cong\Z_{2^u}\oplus\Z_{2^u}\oplus\Z_{2^k},\qquad\Ke^{-1}(H_{r,2u})\cong\Z_{2^u},
\]
and $\Ke^0(H_{r,2u})$ is generated by $\beta$, $\beta\alpha$ and $\alpha$. Since $\Ke^0(S^{2u+1}\vee\Sigma^{2u+1}\RP^{r-1})=0$, sequence~\eqref{eq:4} shows that $\kappa_0^*\colon\Ke^0(H_{r,2u+1})\to\Ke^0(H_{r,2u})$ is injective. It is also surjective, since $\beta$, $\beta\alpha$ and $\alpha$ are defined on $H_{r,2u+1}$. This proves the assertion on $\Ke^0(H_{r,2u+1})$. Moreover, sequence~\eqref{eq:4} reduces to the short exact sequence
\begin{equation}\label{eq:Fses}
0\to\Ke^{-1}(S^{2u+1}\vee\Sigma^{2u+1}\RP^{r-1})\xrightarrow{q_0^*}\Ke^{-1}(H_{r,2u+1})\xrightarrow{\ \kappa_0^*\ }\Ke^{-1}(H_{r,2u})\to0,
\end{equation}
whose left-hand term is $\Z\oplus\Z_{2^k}$. By the induction hypothesis, $\Ke^{-1}(H_{r,2u})\cong\Z_{2^u}$. So $\kappa_0^*$ has a section by Lemma~\ref{lem:split}. Hence, sequence~\eqref{eq:Fses} splits, and
\[
\Ke^{-1}(H_{r,2u+1})\cong\Z\oplus\Z_{2^k}\oplus\Z_{2^u}.
\]
\end{proof}

For the proof of Theorem~\ref{thm:even}, we need the following two lemmas.

\begin{lemma}\label{lem:deltaH}
Let $r$ be even, $u\geq0$ and $N=\dim H_{r,2u+1}=r+2u$. Then the connecting homomorphism
\[
\delta_H\colon H^{N-1}(H_{r,2u})\to H^N(S^{2u+1}\vee\Sigma^{2u+1}\RP^{r-1})
\]
of the cofibre sequence $H_{r,2u}\hookrightarrow H_{r,2u+1}\to S^{2u+1}\vee\Sigma^{2u+1}\RP^{r-1}$ is multiplication by two.
\end{lemma}

\begin{proof}
Since $r$ is even, $H_{r,2u}$ is orientable, whereas $H_{r,2u+1}$ is not (see Section~\ref{sec:mod2}). Hence, $H^{N-1}(H_{r,2u})\cong\Z$ and $H^N(H_{r,2u+1})\cong\Z_2$. Furthermore, $H^N(S^{2u+1}\vee\Sigma^{2u+1}\RP^{r-1})\cong H^{r-1}(\RP^{r-1})\cong\Z$. Since $H^N(H_{r,2u})=0$, the cohomology sequence of the cofibre sequence gives the exact sequence
\[
H^{N-1}(H_{r,2u})\cong\Z\xrightarrow{\ \delta_H\ }\Z\to H^N(H_{r,2u+1})\cong\Z_2\to0.
\]
Hence, $\delta_H$ is multiplication by two.
\end{proof}

\begin{lemma}\label{lem:edge}
Let $r$ be even, $m\geq0$ and $X=S^m\vee\Sigma^m\RP^{r-1}$. Then the edge homomorphism
\[
e\colon H^{m+r-1}(X)\to\Ke^{m+r-1}(X)
\]
of the Atiyah--Hirzebruch spectral sequence is an isomorphism, and both groups are isomorphic to $\Z$.
\end{lemma}

\begin{proof}
Since $r-1$ is odd and $r\geq2$, we have $H^{m+r-1}(S^m)=0$ and $\Ke^{m+r-1}(S^m)=0$. So we may replace $X$ by $\Sigma^m\RP^{r-1}$. Since $e$ commutes with suspension, we may also take $m=0$. Consider the cofibre sequence $\RP^{r-2}\hookrightarrow\RP^{r-1}\xrightarrow{c}S^{r-1}$. It gives the exact sequence
\[
\Ke^{-2}(\RP^{r-2})\to\Ke^{-1}(S^{r-1})\xrightarrow{\ c^*\ }\Ke^{-1}(\RP^{r-1})\to\Ke^{-1}(\RP^{r-2}).
\]
Here, $\Ke^{-2}(\RP^{r-2})\cong\Ke^0(\RP^{r-2})$ is finite, $\Ke^{-1}(S^{r-1})\cong\Z$, and $\Ke^{-1}(\RP^{r-2})=0$. Hence, $c^*$ is an isomorphism on $\Ke^{-1}$. In the same way, $c^*$ is an isomorphism on $H^{r-1}$. Now consider the commutative square
\[
\begin{tikzcd}
H^{r-1}(S^{r-1})\arrow[r,"e"]\arrow[d,"c^*"',"\cong"]&\Ke^{-1}(S^{r-1})\arrow[d,"c^*","\cong"']\\
H^{r-1}(\RP^{r-1})\arrow[r,"e"]&\Ke^{-1}(\RP^{r-1})
\end{tikzcd}
\]
The top map is an isomorphism, since the spectral sequence of a sphere has only one non-zero column. Hence, the bottom map is an isomorphism.
\end{proof}

\begin{proof}[Proof of Theorem~\ref{thm:even}]

Let $r=2k$.
We use induction on $s$, starting with $H_{r,0}=\RP^{2k-1}$. As part of the induction, we also prove that $i^*\colon\Ke^{-1}(M_{r,s})\to\Ke^{-1}(H_{r,s})$ is surjective for $s$ odd.

\medskip\noindent\emph{Case $s=2u\geq2$.} Consider the long exact sequence~\eqref{eq:4}. Here $r\geq4$, since $(r,s)\neq(2,2)$. By the induction hypothesis,
\[
\Ke^0(H_{r,2u-1})\cong\Z_{2^{u-1}}\oplus\Z_{2^{u-1}}\oplus\Z_{2^k},\qquad\Ke^{-1}(H_{r,2u-1})\cong\Z\oplus\Z_{2^{k-1}},
\]
$\Ke^0(H_{r,2u-1})$ is generated by $\beta$, $\beta\alpha$ and $\alpha$, and $i^*\colon\Ke^{-1}(M_{r,2u-1})\to\Ke^{-1}(H_{r,2u-1})$ is surjective. By this surjectivity and Lemma~\ref{lem:nonzero}, the image of $q_0^*$ is $\Z_2\oplus\Z_2$, generated by $\beta^u$ and $\beta^u\alpha$. Since $\beta$, $\beta\alpha$ and $\alpha$ are defined on $H_{r,2u}$, the map $\kappa_0^*\colon\Ke^0(H_{r,2u})\to\Ke^0(H_{r,2u-1})$ is surjective. The assertion on $\Ke^0(H_{r,2u})$ now follows as in the proof of Theorem~\ref{thm:odd}.

Next, consider the exact sequence
\[
\Ke^{-1}(S^{2u}\vee\Sigma^{2u}\RP^{r-1})\xrightarrow{\ q_0^*\ }\Ke^{-1}(H_{r,2u})\xrightarrow{\ \kappa_0^*\ }\Ke^{-1}(H_{r,2u-1})\xrightarrow{\ \delta_0\ }\Ke^0(S^{2u}\vee\Sigma^{2u}\RP^{r-1}).
\]
The map $q_0^*$ is injective, since $\kappa_0^*$ is surjective on $\Ke^0$. As in the proof of Theorem~\ref{thm:odd}, $\delta_0$ maps the summand $\Z=p^*\Ke^{-1}(\RP^{2u-1})$ onto $2\Ke^0(S^{2u})$, and it maps the torsion subgroup $\Z_{2^{k-1}}$ into $\Ke^0(\Sigma^{2u}\RP^{r-1})\cong\Z_{2^{k-1}}$. Since $\coker\delta_0\cong\Z_2\oplus\Z_2$, we get $\ker\delta_0\cong\Z_2$. Hence, we obtain the short exact sequence
\begin{equation}\label{eq:6}
0\to\Ke^{-1}(S^{2u}\vee\Sigma^{2u}\RP^{r-1})\cong\Z\xrightarrow{q_0^*}\Ke^{-1}(H_{r,2u})\to\Z_2\to0.
\end{equation}
The K\"unneth relation~\eqref{eq:uct} and Theorem~\ref{thm:mod2} show that $\Ke^{-1}(H_{r,2u})$ is torsion-free. Hence, $\Ke^{-1}(H_{r,2u})\cong\Z$.

\medskip\noindent\emph{Case $s=2u+1$.} For $u=0$, we start the induction with $H_{r,0}=\RP^{2k-1}$. In this case, $\Ke^0(H_{r,0})\cong\Z_{2^{k-1}}$, generated by $\alpha$, and $\Ke^{-1}(H_{r,0})\cong\Z$ \cite{Adams}. For $u\geq1$, the induction hypothesis gives $\Ke^0(H_{r,2u})\cong\Z_{2^u}\oplus\Z_{2^u}\oplus\Z_{2^k}$, generated by $\beta$, $\beta\alpha$ and $\alpha$, and $\Ke^{-1}(H_{r,2u})\cong\Z$. In both cases, the generators of $\Ke^0(H_{r,2u})$ are defined on $H_{r,2u+1}$. Hence, $\kappa_0^*$ is surjective on $\Ke^0$, and sequence~\eqref{eq:4} gives the exact sequence
\begin{equation}\label{eq:7}
\begin{aligned}
&\Ke^{-1}(H_{r,2u+1})\xrightarrow{\kappa_0^*}\Ke^{-1}(H_{r,2u})\xrightarrow{\delta_0}\Ke^0(S^{2u+1}\vee\Sigma^{2u+1}\RP^{r-1})\\
&\qquad\xrightarrow{q_0^*}\Ke^0(H_{r,2u+1})\xrightarrow{\kappa_0^*}\Ke^0(H_{r,2u})\to0.
\end{aligned}
\end{equation}
Here, $\Ke^{-1}(H_{r,2u})\cong\Z$ and $\Ke^0(S^{2u+1}\vee\Sigma^{2u+1}\RP^{r-1})\cong\Ke^{-1}(\RP^{r-1})\cong\Z$. So the $K$-groups of $H_{r,2u+1}$ are determined by $\delta_0$. We show that $\delta_0$ is an isomorphism for $u>0$ and multiplication by two for $u=0$. Let $N=\dim H_{r,2u+1}=r+2u$. We compare $\delta_0$ with the connecting homomorphism $\delta_H$ in integral cohomology, which is multiplication by two by Lemma~\ref{lem:deltaH}. For this, we use the edge homomorphisms $e$ of the Atiyah--Hirzebruch spectral sequence in the top degree.

First, we determine the edge homomorphism $e$ of $H_{r,2u}$ in degree $N-1$. For $u=0$, we have $H_{r,0}=\RP^{r-1}$, and $e$ is an isomorphism by Lemma~\ref{lem:edge} with $m=0$. For $u>0$, we use the commutative square
\[
\begin{tikzcd}
H^{N-1}(S^{2u}\vee\Sigma^{2u}\RP^{r-1})\arrow[r,"e","\cong"']\arrow[d,"q_0^*"',"\cong"]&\Ke^{-1}(S^{2u}\vee\Sigma^{2u}\RP^{r-1})\arrow[d,"q_0^*"]\\
H^{N-1}(H_{r,2u})\arrow[r,"e"]&\Ke^{-1}(H_{r,2u})
\end{tikzcd}
\]
The top map is an isomorphism by Lemma~\ref{lem:edge}. The left-hand map is an isomorphism, since $H_{r,2u-1}$ is non-orientable of dimension $N-2$. The right-hand map is multiplication by two by sequence~\eqref{eq:6}. Hence, $e$ is multiplication by two.

Next, consider the square
\[
\begin{tikzcd}
H^{N-1}(H_{r,2u})\arrow[r,"e"]\arrow[d,"\delta_H"']&\Ke^{-1}(H_{r,2u})\arrow[d,"\delta_0"]\\
H^{N}(S^{2u+1}\vee\Sigma^{2u+1}\RP^{r-1})\arrow[r,"e","\cong"']&\Ke^0(S^{2u+1}\vee\Sigma^{2u+1}\RP^{r-1})
\end{tikzcd}
\]
The square commutes, since the edge homomorphisms commute with the connecting homomorphisms. All four groups in the square are isomorphic to $\Z$. The bottom map is an isomorphism by Lemma~\ref{lem:edge}, and $\delta_H$ is multiplication by two by Lemma~\ref{lem:deltaH}. Hence, $\delta_0\circ e$ is multiplication by two. If $u>0$, then the top map $e$ is multiplication by two, and so $\delta_0$ is an isomorphism. If $u=0$, then $e$ is an isomorphism, and so $\delta_0$ is multiplication by two.

In both cases, $\delta_0$ is injective. So, by sequence~\eqref{eq:4}, the map $q_0^*$ is an isomorphism
\[
\Ke^{-1}(S^{2u+1}\vee\Sigma^{2u+1}\RP^{r-1})\cong\Z\oplus\Z_{2^{k-1}}\xrightarrow{\ \cong\ }\Ke^{-1}(H_{r,2u+1}).
\]
In this degree, the map $\rho$ in diagram~\eqref{eq:ladder} is surjective, since $\Ke^0(\RP^r)\to\Ke^0(\RP^{r-1})$ is surjective. Hence, $\Ke^{-1}(H_{r,2u+1})=i^*(\mathrm{im}\,q_1^*)$. In particular, $i^*$ is surjective.

If $u>0$, then $\delta_0$ is an isomorphism, and sequence~\eqref{eq:7} gives $\Ke^0(H_{r,2u+1})\cong\Ke^0(H_{r,2u})$. If $u=0$, then $\delta_0$ is multiplication by two, and sequence~\eqref{eq:7} gives the short exact sequence
\[
0\to\Z_2\to\Ke^0(H_{r,1})\to\Ke^0(H_{r,0})\cong\Z_{2^{k-1}}\to0,
\]
in which $\alpha$ maps to a generator of $\Ke^0(H_{r,0})$. If $k\geq2$, then $\Tor(\Ke^{-1}(H_{r,1}),\Z_2)\cong\Z_2$. By Theorem~\ref{thm:mod2} and the K\"unneth relation~\eqref{eq:uct}, $\Ke^0(H_{r,1})$ is then cyclic. Hence, $\Ke^0(H_{r,1})\cong\Z_{2^k}$. It is generated by $\alpha$, since $\alpha$ maps to a generator of $\Ke^0(H_{r,0})\cong\Z_{2^{k-1}}$ and $k\geq2$. If $k=1$, then $\Ke^0(H_{2,1})\cong\Z_2$. It is generated by $\alpha$, since the first Chern class of $\xi_2\otimes\mathbb C$, restricted to $H_{2,1}$, reduces mod 2 to $b^2=ab\neq0$.
\end{proof}

Next, we treat the case $(r,s)=(2,2)$.

\begin{proposition}\label{prop:22}
$\Ke^0(H_{2,2})\cong\Z_2\oplus\Z_2$, generated by $\alpha$ and $\beta$, with $\beta\alpha=0$, and $\Ke^{-1}(H_{2,2})\cong\Z$. In particular,
\[
K^0(H_{2,2})\cong\Z[\alpha,\beta]/(\alpha^2,\ \beta^2,\ 2\alpha,\ 2\beta,\ \alpha\beta).
\]
\end{proposition}

\begin{proof}
By the proof of Theorem~\ref{thm:even} for $(r,s)=(2,1)$, $\Ke^0(H_{2,1})\cong\Z_2$, generated by $\alpha$, and $\Ke^{-1}(H_{2,1})=p^*\Ke^{-1}(\RP^1)\cong\Z$ by Lemma~\ref{lem:section}. Consider the long exact sequence~\eqref{eq:4} for $(r,s)=(2,2)$. Since $\Ke^0(\Sigma^2\RP^1)=0$, we have $\Ke^0(S^2\vee\Sigma^2\RP^1)=\Z g$. By Lemma~\ref{lem:delta0}, $\delta_0\colon\Ke^{-1}(H_{2,1})\to\Z g$ is multiplication by two. Since $\alpha$ is defined on $H_{2,2}$, the map $\kappa_0^*$ is surjective on $\Ke^0$. Hence, we get the exact sequence
\[
0\to\Z_2\xrightarrow{q_0^*}\Ke^0(H_{2,2})\xrightarrow{\kappa_0^*}\Ke^0(H_{2,1})\to0.
\]
Here, $\Z_2$ is generated by the class of $g$, and $q_0^*(g)=\beta$ by Proposition~\ref{prop:q1}. Hence, $\beta$ has order two, and $\Ke^0(H_{2,2})$ is a group of order four, generated by $\alpha$ and $\beta$, both of order two.

Next, we show that $\beta\alpha=0$. Since $\beta$ restricts to zero on $H_{2,1}$, so does $\beta\alpha$. So $\beta\alpha$ lies in the image of $q_0^*$, that is, $\beta\alpha\in\{0,\beta\}$. Since $\alpha$ has order two, $\alpha^2=-2\alpha=0$. If $\beta\alpha=\beta$, then $\beta=\beta\alpha=(\beta\alpha)\alpha=\beta\alpha^2=0$, which is a contradiction. Hence, $\beta\alpha=0$.

Finally, $\delta_0$ is injective and $\kappa_0^*$ is surjective on $\Ke^0$. So sequence~\eqref{eq:4} gives $\Ke^{-1}(H_{2,2})\cong\Ke^{-1}(S^2\vee\Sigma^2\RP^1)\cong\Ke^{-1}(\RP^1)\cong\Z$. The ring structure follows from $\alpha^2=0$, $\beta^2=-2\beta=0$ and $\beta\alpha=0$.
\end{proof}

\begin{remark}
The surface $H_{2,1}$ is the Klein bottle. For a surface $X$, the Atiyah--Hirzebruch spectral sequence gives $\Ke^0(X)\cong H^2(X;\Z)$ and $\Ke^{-1}(X)\cong H^1(X;\Z)$. Hence, $\Ke^0(H_{2,1})\cong\Z_2$ and $\Ke^{-1}(H_{2,1})\cong\Z$, in agreement with Theorem~\ref{thm:even}.
\end{remark}

\begin{proof}[Proof of Corollary~\ref{cor:ring}]

Let $R$ denote the ring on the right-hand side. The given relations hold in $K^0(H_{r,s})$, since they hold for $\xi_r-1$ and $\xi_s-1$, so there is a ring homomorphism $R\to K^0(H_{r,s})$. It is surjective by Theorems~\ref{thm:odd} and~\ref{thm:even}. Let $I\subset R$ be the ideal generated by $\alpha$ and $\beta$. It maps onto $\Ke^0(H_{r,s})$, and $R=\Z\cdot1\oplus I$ as abelian groups. By the relations $\alpha^2=-2\alpha$ and $\beta^2=-2\beta$, every monomial $\alpha^i\beta^j$ with $i+j\geq1$ is an integer multiple of $\alpha$, $\beta$ or $\alpha\beta$. Hence, $I$ is generated as an abelian group by $\alpha$, $\beta$ and $\alpha\beta$. In $R$, we have $2^k\alpha=0$ and $2^u\beta=0$, and hence $2^u\alpha\beta=\alpha\cdot2^u\beta=0$. Therefore, $I$ is a quotient of $\Z_{2^k}\oplus\Z_{2^u}\oplus\Z_{2^u}$, and so it has order at most $2^{k+2u}$. This is the order of $\Ke^0(H_{r,s})$. So $I\to\Ke^0(H_{r,s})$ is bijective, and $R\to K^0(H_{r,s})$ is an isomorphism.
\end{proof}

\begin{remark}
The ring structure of $K^*(H_{r,s})$ is not completely determined, since the products of the torsion elements of $\Ke^{-1}(H_{r,s})$ that come from the $\Tor$ term of the K\"unneth sequence are not known.
\end{remark}

\subsection*{Acknowledgements}
We used the AI assistant Claude to improve the language of the manuscript. It also helped to simplify the induction step in Proposition~\ref{prop:E4} by using the long exact sequence in $d_3$-cohomology. To prove the non-vanishing of $\beta^u\alpha$, we used Claude to compare the long exact $K$-theory sequences of the pairs $(M_{r,s},M_{r,s-1})$ and $(H_{r,s},H_{r,s-1})$. This comparison also helped to determine the torsion subgroup of $\Ke^{-1}(H_{r,s})$ in Theorem~\ref{thm:odd}, which was originally computed only up to an extension. We take full responsibility for the content of the article.

\end{document}